%% file: main.tex
\documentclass[11pt,a4paper]{article}
\usepackage[T1]{fontenc}
\usepackage{lmodern}
\usepackage{amsmath,amssymb,amsthm}
\usepackage{microtype}
\usepackage[width=158mm,height=242mm,headheight=15pt,headsep=14pt]{geometry}
\usepackage{xcolor}
\usepackage{tikz}
\definecolor{ink}{RGB}{24,72,91}
\usepackage[colorlinks=true,allcolors=ink,bookmarksnumbered=true,
  pdftitle={Torsion in flag complexes and the size of Moore spaces},
  pdfauthor={Juntao Jin, Zhun Xiao, Xuting Li, Jingtao Lei},
  pdfkeywords={flag complexes, homology torsion, Moore spaces, triangle removal}]{hyperref}
\newtheorem{theorem}{Theorem}[section]
\newtheorem{corollary}[theorem]{Corollary}
\newtheorem{proposition}[theorem]{Proposition}
\newtheorem{lemma}[theorem]{Lemma}
\numberwithin{equation}{section}
\newcommand{\doiurl}[1]{\mbox{\url{https://doi.org/#1}}}
\begin{document}
\thispagestyle{plain}
\begin{center}
  {\LARGE\bfseries Torsion in flag complexes\\[3pt]and the size of Moore spaces\par}
  \vspace{8pt}
  {\normalsize Juntao Jin, Zhun Xiao, Xuting Li, and Jingtao Lei\par}
\end{center}
\begin{abstract}
We study the minimum number $t(m)$ of vertices of a flag complex whose
first integral homology contains an element of order $m$. Without the
flag condition this minimum has order $\sqrt{\ln m}$. We prove that
$t(m)/\sqrt{\ln m}$ tends to infinity as $m$ tends to infinity through
the integers. For $m\ge 2$ let $u(m)$ be the minimum number of vertices
of a pure two-dimensional flag complex homotopy equivalent to the
mapping cone of a degree $m$ map of the circle. We construct such models
for every $m$ and prove that
$u(m)\le\sqrt{\ln m}\exp\!\bigl(O(\sqrt{\ln\ln m})\bigr)$ as $m\to\infty$.
Thus both minima are $(\ln m)^{1/2+o(1)}$. The same exponent holds
when we prescribe any finite abelian group of order $m$ as the entire
first integral homology group. For the lower bound we use
triangle removal to show that the image of doubling on the first homology
torsion subgroup of any $n$-vertex flag complex has order $\exp(o(n^2))$.
A binary recurrence gives a model with one layer of bounded size per
digit. We use a variant of Behrend's construction to identify vertices
in distant layers so that every edge and triangle lifts uniquely. A
cone on the image of a spanning tree then recovers the original
homotopy type.
\end{abstract}

\noindent{\small\textit{Keywords.} Flag complexes, homology torsion, Moore spaces,
triangle removal.\par}
\noindent{\small\textit{Mathematics Subject Classification (2020).} 05E45, 05C35, 55U10.\par}

\input{chapters/01-introduction}
\input{chapters/02-lower}
\clearpage
\input{chapters/03-compression}
\input{chapters/04-moore}

\clearpage
\begingroup
\small\raggedright

\endgroup

\bigskip
\begingroup\small\raggedright
\noindent\textbf{Juntao Jin} (Corresponding author): Central South University, Changsha, China; \href{mailto:7805240210@csu.edu.cn}{\texttt{7805240210@csu.edu.cn}}\par
\smallskip\noindent
\textbf{Zhun Xiao}: Wuhan University, Wuhan, China; \href{mailto:2024302011049@whu.edu.cn}{\texttt{2024302011049@whu.edu.cn}}\par
\smallskip\noindent
\textbf{Xuting Li}: Dundee International Institute of Central South University, Changsha, China; Faculty of Science Engineering and Business, University of Dundee, Dundee, United Kingdom; \href{mailto:2665956@dundee.ac.uk}{\texttt{2665956@dundee.ac.uk}}\par
\smallskip\noindent
\textbf{Jingtao Lei}: \href{mailto:2617549@dundee.ac.uk}{\texttt{2617549@dundee.ac.uk}}\par
\endgroup
\end{document}

%% file: chapters/01-introduction.tex
\section{Introduction}\label{sec:intro}

How many vertices does a simplicial complex $X$ need for its first integral
homology to contain an element of order $m$? Write
$T=\operatorname{Tor}H_1(X;\mathbb Z)$. For unrestricted complexes on
$n$ vertices, Kalai's enumeration~\cite{Kalai} gives examples with
$\ln|T|=\Theta(n^2)$. Newman~\cite[Theorem~1]{Newman} proved that
prescribing $T$ costs $\Theta(\sqrt{\ln |T|})$ vertices. Thus the answer
is $\Theta(\sqrt{\ln m})$: take $T=C_m=\mathbb Z/m\mathbb Z$ for the upper
bound and use $|T|\ge m$ for the lower bound. Passing to the two-skeleton
preserves first homology.

A complex is flag if every clique in its one-skeleton spans a face.
Equivalently, it is the clique complex $X(G)$ of a graph
$G$. We ask how this condition changes the minimum. All graphs here are
finite and simple, and all complexes are finite. Write $f_0(X)$ for the
number of vertices of $X$. For each integer
$m\ge 2$, let $t(m)$ be the minimum of $f_0(X)$ over flag complexes $X$
of any dimension for which $H_1(X;\mathbb Z)$ contains an element of
order $m$. For a second minimum we prescribe the homotopy type. Let
$M_m=S^1\cup_{z\mapsto z^m}D^2$ be the mapping cone of the degree $m$
covering of the circle. We write $u(m)$ for the minimum of $f_0(X)$ over pure
two-dimensional flag complexes $X$ homotopy equivalent to $M_m$.
Purity here means that every maximal face is a triangle. We identify a
simplicial complex with its geometric realization when discussing
homotopy. All logarithms are natural.

\begin{theorem}\label{thm:main}
For every integer $m\ge 2$ we have $t(m)\le u(m)<\infty$. As $m$ tends
to infinity through the integers,
\[
    \frac{t(m)}{\sqrt{\ln m}}\longrightarrow\infty,
    \qquad
    u(m)\le \sqrt{\ln m}\,\exp\!\bigl(O(\sqrt{\ln\ln m})\bigr).
\]
In particular, both $t(m)$ and $u(m)$ are $(\ln m)^{1/2+o(1)}$.
\end{theorem}

Corollary~\ref{cor:abelian} gives the same upper bound for a wedge of
Moore spaces, with $m$ replaced by the order of its first homology group.

The Ruzsa--Szemer\'edi $(6,3)$ theorem~\cite{RS} bounds the number of
edges we need to mark in the proof of the lower bound. For the upper
bound we use a variant of Behrend's construction~\cite{Behrend} to
prevent new triangles when we identify vertices.

To compare the bounds for a fixed number of vertices, let $a(n)$ be the
maximum number of edges in an $n$-vertex graph in which each edge lies in
exactly one triangle. Then $a(n)/3$ is the maximum size of a linear
triple system with no three triples on at most six points. Indeed, when
no two triples share a pair, three triples span at most six points exactly
when their three pairwise intersections form an extra triangle in the
graph of covered pairs. For every flag complex on $n\ge3$ vertices,
Proposition~\ref{prop:image} gives
\[
 \ln|2T|\le a(n)\ln\!\left(\frac{12\mathrm e n^2}{a(n)}\right)=o(n^2).
\]
On the other hand, for each sufficiently large $n$ there is a pure
two-dimensional flag model of $M_m$ on at most $n$ vertices with
$\ln m\ge n^2\exp(-O(\sqrt{\ln n}))$. To see this, take
$m=\lfloor\exp(n^2\exp(-C\sqrt{\ln n}))\rfloor$ in Theorem~\ref{thm:main}
with $C$ sufficiently large. Here $T=C_m$, so $|2T|\ge m/2$.

For $m=2,3$ the two minima coincide. Since $M_2$ is the real projective
plane, Adamaszek's classification~\cite[Theorem~1 and Section~3]{Adamaszek}
gives $t(2)=u(2)=11$. Espinoza~et~al.~\cite[Proposition~3.2]{Espinoza}
show that odd torsion in first homology requires at least $13$ vertices.
Their Theorem~3.1 gives $X(G_{13})\simeq M_3$. Its proof shows that
$G_{13}$ is $K_4$-free and every edge lies in a triangle, so the model
is pure and $t(3)=u(3)=13$.

For general $m$, Booms-Peot, Erman and Yang~\cite{BEY} construct a two-dimensional
flag complex on $O(\ln m)$ vertices with first homology
$\mathbb Z^{k-1}\oplus C_m$, where $k$ counts the ones
in the binary expansion of $m$. When $k>1$, the free summand precludes
a homotopy equivalence with $M_m$.

A logarithmic bound for $u(m)$ follows from the
construction of Babenko, Balacheff and Bulteau for the simplicial
complexity of cyclic groups \cite[proof of Lemma~4.1]{BBB}. They attach
a disk to a telescope of M\"obius bands. The telescope deformation retracts
onto a circle, and the attaching loop has degree $m$ after retraction.
We may homotope the attaching map into that circle
\cite[Proposition~0.18]{Hatcher} and extend the deformation by the identity
on the disk. This gives the homotopy type of $M_m$. Their pure
two-dimensional triangulation has $O(\ln m)$ triangles, hence also
$O(\ln m)$ nonempty faces. Its barycentric subdivision is flag since
pairwise comparable faces form a chain. This gives $u(m)=O(\ln m)$.

To improve the upper bound we revisit the vertex identifications in
Newman's pattern complex \cite[Section~2]{Newman}. In dimension two,
a proper coloring with distinct unordered color pairs on the edges
preserves the torsion in first homology when we identify equal colors and take
the images of the faces. Two difficulties arise for flag models. A path
colored $a,b,c,a$ gives an unfilled three-cycle in the image. A path
colored $a,b,c,d,a$ gives a flag four-cycle, so even a flag image can
acquire a new loop. Both examples extend to pure two-dimensional flag
sources by adjoining a triangle to each edge of the path, using a fresh
vertex and color for each triangle.

We arrange a model of $M_m$ in layers of bounded size, one per binary
digit, with edges only within or between consecutive layers. For such
complexes Theorem~\ref{thm:compression} uses labels that give every
edge and every three-clique of the image graph a unique lift. We can
then recover the homotopy type by attaching a cone along the image of a
spanning tree. A collar keeps the attachment flag and costs only one
extra vertex per vertex of the image, besides the cone point.

The lower bound comes from marking the edges of a maximal subgraph in
which each edge lies in exactly one triangle. Maximality lets us eliminate
edge generators until each triangle relation involves at most two
unmarked ones. Setting the marked generators to zero then leaves only
relations that kill a generator or identify two up to sign. The signs
explain why we bound the image $2T$ of doubling rather than $T$ itself.

%% file: chapters/02-lower.tex
\section{The image of doubling}\label{sec:lower}

\begin{proposition}\label{prop:image}
Let $G$ be a graph on $n$ vertices and let
$T=\operatorname{Tor}H_1(X(G);\mathbb Z)$.
Then, uniformly over all such graphs with $n\ge3$,
\[
    \ln |2T|\le a(n)\ln\!\left(\frac{12\mathrm e n^2}{a(n)}\right)=o(n^2),
    \qquad 2T=\{2x:x\in T\}.
\]
\end{proposition}

In the presentation by edges and triangle boundaries we will mark a small
set of edges. After eliminating some of the other edges, each relation
will involve at most two unmarked generators. Once the marked generators
are set to zero, a cycle of identifications up to sign can equate a generator
with its own negative. The next lemma bounds what survives doubling in
the original group by keeping track of the marked rows.

\begin{lemma}\label{lem:marked}
Let $D$ be an integer matrix of rational rank $r$ with $k$ marked rows.
Suppose that each column has $\ell^1$-norm at most six and that its
restriction to the unmarked rows has at most two nonzero entries, each
$\pm1$. For $U=\operatorname{Tor}(\operatorname{coker}D)$ we have
\[
    |2U|\le \binom{r}{s}12^s
    \quad\text{for some } 0\le s\le\min\{k,r\}.
\]
\end{lemma}

\begin{proof}
We use columns as relations and rows as generators. If $r=0$, then $U$
is trivial and we take $s=0$. Otherwise choose any nonsingular $r\times r$
submatrix $P$ of $D$. Let $\pi$ project the target of $D$ onto the
coordinates indexed by the chosen rows. Since $\pi D$ still has rank $r$,
$\pi$ is injective on $\operatorname{im}D$. Thus the induced surjection
\[
    \operatorname{coker}D \longrightarrow \operatorname{coker}(\pi D)
\]
has kernel $\ker\pi/(\ker\pi\cap\operatorname{im}D)\cong\ker\pi$, which is
free abelian. Hence $U$ embeds in $\operatorname{coker}(\pi D)$. This group
is a quotient of $B=\operatorname{coker}P$ by the relations from the
omitted columns.
A surjection of abelian groups restricts to a surjection on the images of
doubling, so $|2U|\le |2B|$.

Let $s$ be the number of marked rows in $P$ and let $A$ consist of its
$r-s$ unmarked rows. Projection induces a surjection from $B$ onto
$C=\operatorname{coker}A$. Both groups are finite since $|B|=|\det P|$.
We claim that $2C=0$. In fact, any finite abelian group presented by
columns of the form allowed in $A$ is killed by two. Join two generators
when a relation identifies one with the other up to sign. In each
connected component, use the relations along a spanning tree to express
all generators as signed copies of a single generator $y$. Each remaining
relation in the component is trivial or has the form $y=0$ or $2y=0$.
Finiteness excludes a free generator, including in a component with just
one vertex. This proves the claim and gives
\[
    |2B|\le |\ker(B\longrightarrow C)|=\frac{|\det P|}{|C|}.
\]

Expand $\det P$ along its $s$ marked rows. Each restricted column $v$
satisfies $\|v\|_2\le\|v\|_1\le6$, so Hadamard's inequality bounds each determinant
on these rows by $6^s$ in absolute value.
Each complementary submatrix $Q$ consists of all rows and $r-s$ columns
of $A$. Whenever $Q$ is nonsingular, $\operatorname{coker}Q$ is finite
and the same spanning tree argument shows that doubling kills it.
The classes of the $s$ columns of $A$ outside $Q$ generate the kernel of
the natural surjection $\operatorname{coker}Q\longrightarrow C$. Each class
has order at most two, so the kernel has order at most $2^s$. Consequently
\[
    |\det Q|\le 2^s|C|.
\]
This also holds for a singular $Q$ and for the empty matrix, whose
determinant is one. Summing over the $\binom{r}{s}$ choices of columns
for the marked rows and dividing by $|C|$ proves the lemma.
\end{proof}

\begin{proof}[Proof of Proposition~\ref{prop:image}]
Write $K=X(G)$ and take integral chains. The sequence
\[
    0\longrightarrow H_1(K;\mathbb Z)
     \longrightarrow C_1(K)/\operatorname{im}\partial_2
     \xrightarrow{\ \partial_1\ } \operatorname{im}\partial_1
     \longrightarrow 0
\]
is exact, and $\operatorname{im}\partial_1$ is free as a subgroup of $C_0(K)$.
Thus the torsion subgroup of the middle group is $T$. Orient the edges
and triangles arbitrarily.
Every triangle of $G$ is a face of $K$, so its signed boundary is a
relation among the edge generators.

First consider any $n$-vertex graph $F$ in which each edge lies in
exactly one triangle. If $F$ has $f$ triangles, then $|E(F)|=3f$ and
$F$ contains $6f\le n(n-1)=o(n^3)$ labeled copies of the triangle. By the triangle
removal lemma~\cite[Theorem~1]{Fox}, for every $\varepsilon>0$ and all
sufficiently large $n$ one can make $F$ triangle-free by deleting at most
$\varepsilon n^2$ edges. As the triangles are edge-disjoint, at least $f$
deletions are necessary. Thus $f=o(n^2)$ uniformly in $F$. Taking $F$
with the maximum number of edges gives $a(n)=3f=o(n^2)$.

Now choose such an $F$ inclusion-maximal among spanning subgraphs of
$G$, allowing isolated vertices. Mark its $k=3f$ edges. For each edge
$uv$ of $G$ outside $F$ whose
endpoints have a common neighbor $w$ in $F$, choose one such $w$ and
eliminate $uv$ using the relation from $uvw$. Its coefficient is a unit
and the two other edges are marked. Thus the chosen relations have
distinct pivots and we may make all substitutions simultaneously.
Remove each pivot and its defining relation, retaining every other
relation after substitution. This gives a presentation matrix $D$ for
the same group. Each of the three original terms contributes at most two
signed generators, so each column has $\ell^1$-norm at most six.

The surviving unmarked edges form a triangle-free subgraph. Indeed, suppose
three of them form a triangle and add its edges to $F$. Any triangle
using two new edges would be the added triangle itself. A triangle using
exactly one new edge would supply a common neighbor in $F$ for its endpoints,
contrary to its survival. The enlarged subgraph would still have exactly
one triangle through each edge, contradicting maximality. Since each
substitution introduces only marked generators, every column of $D$ has
at most two unmarked entries different from zero, each $\pm1$.

For $n\ge3$, a triangle and $n-3$ isolated vertices show that
$a(n)\ge3$, while $a(n)\le\binom n2<n^2$ by simplicity.
Apply Lemma~\ref{lem:marked} with $r\le\binom n2$ and $s\le k\le a(n)$.
If $s=0$, then $\ln|2T|=0$. Otherwise the bound
$\binom{r}{s}\le (\mathrm e r/s)^s$ gives
\[
    \ln|2T|\le s\ln\!\left(\frac{12\mathrm e n^2}{s}\right)
    \le a(n)\ln\!\left(\frac{12\mathrm e n^2}{a(n)}\right)=o(n^2),
\]
uniformly, since $x\ln(12\mathrm e/x)$ increases on $(0,1]$, tends to
zero at zero, and $s\le k\le a(n)$.
\end{proof}

Can one replace $2T$ by $T$ in Proposition~\ref{prop:image}? Since
$|T|=|T[2]|\,|2T|$, this amounts to bounding the dimension of
$T[2]=\{x\in T:2x=0\}$ over $\mathbb F_2$ by $o(n^2)$ uniformly.
For an individual element we lose at
most a factor of two. If $x$ has order $m$, then $2x$ has order
$m/\gcd(m,2)$ in $2T$. Thus $m\le 2|2T|$. For $n=t(m)$ we have
$n\to\infty$ as $m\to\infty$. Indeed, there are only finitely many graphs
up to isomorphism on a bounded number of vertices, and each has finite
torsion in first homology of its clique complex. Applying
Proposition~\ref{prop:image} to a minimizing graph gives
$\ln m\le \ln 2+o(n^2)$ and hence
\[
    \lim_{m\to\infty}\frac{t(m)}{\sqrt{\ln m}}=\infty.
\]

%% file: chapters/03-compression.tex
\section{Compressing a layered flag complex}
\label{sec:compression}

\begin{theorem}\label{thm:compression}
For each positive integer $b$ there is a constant $C_b$ with the following
property. Let $X$ be a connected pure two-dimensional flag complex whose
vertices are partitioned into $N$ ordered layers of size at most $b$.
Suppose the endpoints of each edge lie in the same layer or in successive
layers. Then there is a pure two-dimensional flag complex $Z$ homotopy
equivalent to $X$ with
\[
   f_0(Z)\le C_b\sqrt N\exp\bigl(C_b\sqrt{\ln N}\bigr).
\]
\end{theorem}

We identify vertices in distant layers, keeping a separate image for each
edge. The main combinatorial issue is that three edges can meet in pairs
after the identification even when their original endpoints do not form a
triangle. We encode the layers so that every triangle in the image graph
lifts to a triangle of $X$. To recover the homotopy type we then attach a
cone along the image of a spanning tree. A triangulated collar on the cone
allows us to control the cliques created by this attachment.

\subsection{A set of slopes}

We use Behrend's sphere construction \cite{Behrend} with a digit range
that accommodates several weighted averages at once.

\begin{lemma}\label{lem:slopes}
Fix a positive integer $a$. For all sufficiently large integers $M$ there
is a set $\mathcal S\subseteq\{0,\ldots,M-1\}$ of size at least
$M\exp(-c_a\sqrt{\ln M})$, where $c_a$ depends only on $a$, such that
\[
    hx+jy=(h+j)z,\qquad x,y,z\in\mathcal S,\qquad h,j\in\{1,\ldots,a\}
\]
implies $x=y=z$.
\end{lemma}

\begin{proof}
Put $q=\lfloor\sqrt{\ln M}\rfloor$, $B=\lfloor M^{1/q}\rfloor$ and
$w=\lfloor B/(2a+1)\rfloor$. Encode the vectors in
$\{0,\ldots,w-1\}^q$ as integers with $q$ base-$B$ digits, allowing
leading zeros. These integers are distinct and less than $B^q\le M$.
The squared norms of the vectors take at most $1+q(w-1)^2$ values.
Let $\mathcal S$ consist of the integers from a largest class of equal squared norm.
For large $M$, the ratio $M^{1/q}/w$ is bounded in terms of $a$, so
\[
    \ln |\mathcal S|\ge q\ln w-\ln(1+qw^2)
          \ge \ln M-O_a\bigl(q+\ln q+(\ln M)/q\bigr).
\]
This gives the stated bound. In the weighted equation the sum at each
digit position on either side is at most $2a(w-1)<B$, so there are no
carries. The digit vector of $z$ is therefore a convex combination of
the vectors of $x$ and $y$ with both coefficients positive. If these two
vectors differed, strict convexity of the squared norm would place the
vector of $z$ strictly inside their sphere.
\end{proof}

\subsection{Lifting edges and triangles}

Take $a=4b$ and, for sufficiently large $N$, put
\[
    M=\left\lceil \sqrt N\exp\bigl(A\sqrt{\ln N}\bigr)\right\rceil
\]
with $2A>c_{4b}$. Then $M\le N$ for all sufficiently large $N$, and
Lemma~\ref{lem:slopes} gives
$M|\mathcal S|\ge M^2\exp(-c_{4b}\sqrt{\ln N})\ge N$.
Thus $|\mathcal S|\ge\lceil N/M\rceil$.
Read the layers in order, repeating a run of $M$ layers followed by three
private layers. Stop at the last layer, even if this truncates a run or a
group of private layers. There are at most $\lceil N/M\rceil$ runs, since
each run except possibly the last has length $M$. Assign a distinct slope
$d\in\mathcal S$ to each run. Each vertex in a private layer receives a label used
nowhere else.

In a run with slope $d$, index the layers locally from $0$ and assign the
vertices in each layer distinct slots $s\in\{0,\ldots,b-1\}$. A vertex
in layer $i$ and slot $s$ receives the label $(t,z)$ given by
\[
     t=b(i\bmod 4)+s,\qquad z=i+td.
\]
We call $t$ its type. The label determines the vertex within its run,
since $i=z-td$ and $s$ is the residue of $t$ modulo $b$. The ranges
$0\le t<4b$ and $0\le z<4bM$ give at most $16b^2M$ labels of this form.
Each group of private layers follows a complete run, so at most $3bN/M$
vertices have private labels. Let $Y$ be the simplicial complex on the
labels used, with faces the images of the faces of $X$, and write
$p\colon X\to Y$ for the label map. Since $N/M\le M$, we have $f_0(Y)=O_b(M)$.

\begin{lemma}\label{lem:layer-lift}
The complex $Y$ is pure two-dimensional and flag. The map $p$ induces
bijections on edges and on triangles.
\end{lemma}

\begin{proof}
The endpoints of every edge have distinct labels, since any edge avoiding
private vertices lies in one run. For such an edge even the types of its
endpoints are distinct. In a single layer the slots differ, and successive
layers use disjoint sets of types. Given the two labels $(t,z_t)$ and
$(u,z_u)$, the signed change of local layer index from the first endpoint
to the second is the unique integer $\delta_{tu}\in\{-1,0,1\}$ satisfying
\[
    \delta_{tu}\equiv\lfloor u/b\rfloor-\lfloor t/b\rfloor\pmod 4.
\]
Consequently the edge determines the slope $d_{tu}$ of its run by
\begin{equation}\label{eq:layer-difference}
    z_u-z_t=\delta_{tu}+(u-t)d_{tu}.
\end{equation}
The slope determines the run and hence both endpoints. For an edge with
one private endpoint, all possible nonprivate neighbors of that endpoint
lie in a single boundary layer of one run, where labels are distinct.
An edge between two private vertices has both endpoints fixed. Thus every
edge of $Y$ lifts uniquely.

Consider a three-clique in the one-skeleton of $Y$ with no private vertex. Its
three types are pairwise distinct, say $t<u<v$. The integer
$\delta_{tu}+\delta_{uv}-\delta_{tv}$ vanishes modulo four by the
residue formula. Its absolute value is at most three, so it vanishes over
the integers. Adding the differences in~\eqref{eq:layer-difference} along
the path through type $u$ now gives
\[
    (u-t)d_{tu}+(v-u)d_{uv}=(v-t)d_{tv}.
\]
Both weights are positive and less than $4b$. Lemma~\ref{lem:slopes}
puts the three lifted edges in the same run. Within that run the labels
specify unique vertices, so the three edges agree at their common ends.

If exactly one vertex is private, its two incident edges lift with their
other ends in the same boundary layer. The labels of those ends satisfy
\eqref{eq:layer-difference} with zero layer change and the slope of this
run, simply by the label formula. Hence the edge between them must lift
in that very run. If exactly two vertices are private, they lie
in the same group of private layers by adjacency, and each has a neighbor
in a run. In a full group of three private layers only
the first and third can touch a run, and these layers are too far apart
to support an edge between them. A truncated group at the end touches
only the preceding run. The two edges to the nonprivate label thus lift
to the same vertex. When all three labels are private, their vertices are
already fixed.

In each case the lifted edges bound a face by flagness of $X$, and edge
uniqueness forces uniqueness of that face. A four-clique in $Y$ would
also lift. Indeed, any two of its triangles containing a given vertex share
an edge through that vertex, so their lifts agree there. The four lifted
vertices would be distinct and pairwise adjacent in $X$, contradicting
flagness and dimension two. This proves flagness of $Y$. Every face is
contained in the image of a triangle by purity of $X$, and each such
image has three distinct vertices.
\end{proof}

\subsection{Recovering the homotopy type}

\begin{proof}[Proof of Theorem~\ref{thm:compression}]
Choose a spanning tree $R$ of the one-skeleton of $X$ and direct its edges
towards a root. Let $H=p(R)$, viewed as a spanning graph in $Y$ with just the
images of the tree edges. Edge uniqueness gives each edge of $H$ a
well-defined direction. The graph $H$ is triangle-free, since any triangle
would lift by Lemma~\ref{lem:layer-lift} to a cycle in $R$.

The graph $H$ need not be induced. For each vertex $v$, however, the
heads of the edges directed out of $v$ in $H$ form an independent set
in the entire one-skeleton of $Y$.
Indeed, an edge between two such heads would complete a triangle. Its
lift would contain two tree edges directed out of the same vertex of $R$,
which is impossible since each vertex has at most one parent.

Adjoin to the one-skeleton of $Y$ a disjoint copy $H'$ of $H$, writing $v'$
for the copy of $v$. Add the vertical edges $vv'$ and, for each directed edge
$v\to w$ of $H$, the diagonal $v'w$. Join a new apex $a$ to all the copied
vertices and to no old vertex, as in Figure~\ref{fig:collar}. Let $Z$ be
the clique complex of this graph.

\begin{figure}[htbp]
\centering
\begin{tikzpicture}[line join=round, font=\small]
  \coordinate (v) at (0,0);
  \coordinate (w) at (2.8,0);
  \coordinate (u) at (0,1.35);
  \coordinate (x) at (2.8,1.35);
  \coordinate (a) at (1.4,2.4);
  \fill[ink!9] (v)--(u)--(w)--cycle;
  \fill[black!7] (u)--(x)--(a)--cycle;
  \draw (v)--(u)--(a)--(x)--(w) (u)--(x);
  \draw[ink,thick] (u)--(w);
  \draw[thick,->,>=stealth] (v)--(1.55,0);
  \draw[thick] (1.55,0)--(w);
  \foreach \pt/\pos/\name in {v/left/v,w/right/w,u/left/v',x/right/w',a/above/a}
    \fill (\pt) circle (1.5pt) node[\pos] {$\name$};
\end{tikzpicture}
\caption{The collar over $v\to w$ and the cone over $v'w'$. The diagonal
$v'w$ puts the two vertical edges in different triangles.}
\label{fig:collar}
\end{figure}
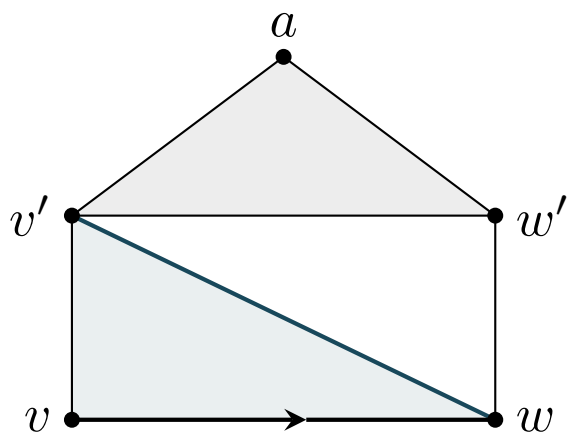

Among the old vertices, the neighbors of $v'$ induce a star with center
$v$ and leaves the heads of the edges out of $v$. Also, two adjacent
copies $v',w'$ with $v\to w$ have exactly one common old neighbor, namely
$w$. The reverse diagonal is absent, and a common old neighbor outside
$\{v,w\}$ would complete a triangle in $H$. Thus the triangles containing
both old and copied vertices are exactly
\[
      [v',v,w]\quad\text{and}\quad [v',w',w]
      \qquad (v\to w\text{ in }H).
\]
The star excludes a clique with one copy and three old vertices. The
common neighbor condition excludes one with two of each. A clique has
at most two copies since $H'$ is triangle-free, and the apex contributes
precisely the cone on $H'$. Thus $Z$ has dimension two. The two triangles
for $v\to w$ cover $vv'$ and $ww'$, respectively, as well as the diagonal
and the copied edge. Since $H$ is connected with at least two vertices,
this covers every vertical edge, even at a sink. Every edge to the apex
lies in a cone triangle. Purity of $Y$ now gives purity of $Z$.

The two mixed triangles for an edge triangulate its product with an
interval. The squares meet along the vertical edges over shared endpoints,
so together they form $H\times[0,1]$ with ends $H$ and $H'$. Their union
$K$ with the cone on $H'$ deformation retracts onto that cone. Thus $Z$
realizes the mapping cone of the inclusion $H\hookrightarrow Y$ with a
collar. We have
$Z=Y\cup K$ and $Y\cap K=H$ as subcomplexes, giving $Z/K\cong Y/H$.

The map $p$ induces a continuous surjection $X/R\to Y/H$. All vertices
of $X$ lie in $R$, and the edges mapping to edges of $H$ are precisely
those of $R$. On the remaining open edges and open triangles the map is
a homeomorphism onto each corresponding open simplex, with each target
open simplex covered once. The induced map is therefore a continuous
bijection from a compact space to a Hausdorff space, hence a homeomorphism.
Collapsing a nonempty contractible subcomplex of a finite CW complex is a
homotopy equivalence \cite[Proposition~0.17]{Hatcher}. Applying this to
$K$ and to $R$ gives
\[
       Z\simeq Z/K\cong Y/H\cong X/R\simeq X.
\]
The construction uses $2f_0(Y)+1=O_b(M)$ vertices. For the finitely many
smaller values of $N$ we may take $Z=X$ and enlarge $C_b$, since
$f_0(X)\le bN$.
\end{proof}

%% file: chapters/04-moore.tex
\section{A binary model for the Moore space}\label{sec:moore}

Newman~\cite[Section~3]{Newman} attributes the doubling telescope to
Speyer. In that construction the final relation combines powers of two
selected by the binary expansion of $m$. Here we update the binary
prefix one digit at a time. A second circle at each digit copies the
initial generator, so that even an addition of one uses only adjacent
layers.

\begin{lemma}\label{lem:binary}
For every integer $m\ge 2$, there is a connected pure two-dimensional
flag complex $X\simeq M_m$ with
\[
    N=1+\lfloor \ln m/\ln 2\rfloor
\]
ordered layers of at most $46$ vertices each. Every edge lies in a single
layer or joins consecutive layers.
\end{lemma}

\begin{proof}
Write $m=(1b_1\cdots b_k)_2$, so $k=N-1\ge 1$. Orient the edges $e_i$
of a path $v_0,\ldots,v_k$ from $v_i$ to $v_{i+1}$. At each $v_i$
attach two oriented four-cycles $x_i,y_i$, each with three new vertices.
Regard them as walks based at $v_i$ in the resulting graph $G$, and
read products from left to right. Attach an initial disk along
$y_0 x_0^{-1}$ and, for each $0\le i<k$, two disks along
\[
    e_i x_{i+1} e_i^{-1} x_i^{-1}
    \qquad\text{and}\qquad
    e_i y_{i+1} e_i^{-1} (y_i^2 x_i^{b_{i+1}})^{-1}.
\]
Attach a final disk along $y_k$. Denote the resulting space by $W$.

Collapse the spanning tree of $G$ consisting of the path and three
edges of each four-cycle. The quotient map is a homotopy equivalence
since the tree is a contractible subcomplex of the CW complex
$W$~\cite[Proposition~0.17]{Hatcher}. The graph becomes a bouquet of
circles. Suppressing constant intervals in the attaching maps changes
them by a homotopy. This preserves the homotopy type of the space by
\cite[Proposition~0.18]{Hatcher} applied to the disjoint union of the
pairs $(D^2,S^1)$.

Let $W_0$ consist of the bouquet and all disks except the final one.
Build $W_0$ from the circle $x_0$ by successively adding a new circle
$z$ and a disk along $zw^{-1}$, where $w$ is a loop in the previous
space. The definitions $z=w$ are
\[
    y_0=x_0,\qquad x_{i+1}=x_i,\qquad
    y_{i+1}=y_i^2 x_i^{b_{i+1}} \quad (0\le i<k),
\]
with the last two taken in pairs in increasing order of $i$.
Represent each disk by a half-disk whose diameter traces $w$ and
whose semicircular arc traces $z$, both from the left endpoint to the
right. The open arc maps homeomorphically onto the new circle minus
its basepoint. Project the half-disk vertically onto its diameter by a
straight-line homotopy. Since the diameter stays fixed pointwise, this
induces a strong deformation retraction onto the previous space even if $w$
traverses an edge repeatedly. It takes $z$ to $w$ up to reparametrization.

Composing in reverse order gives a retraction $r\colon W_0\to x_0$
whose deformation fixes $x_0$ pointwise. Each $r\circ x_i$ has degree one. The degrees
$p_i$ of the loops $r\circ y_i$ satisfy
\[
    p_0=1,\qquad p_{i+1}=2p_i+b_{i+1},
\]
so $p_k=m$. In $W_0$ the final attaching loop $y_k$ is homotopic to
$r\circ y_k$ and hence to $z\mapsto z^m$ on $x_0$, since the degree
classifies circle maps up to homotopy. We may thus use the latter
attaching map by \cite[Proposition~0.18]{Hatcher}. Since the new attaching
loop lies in $x_0$, the deformation of $W_0$ extends by the identity on
the disk and retracts the resulting
space onto $M_m$. This proves $W\simeq M_m$.

We triangulate $W$ using the original graph $G$. The initial walk,
the two walks at position $i$, and the final walk have lengths
$8$, $10$, $14+4b_{i+1}$, and $4$, respectively. The walks have no
immediate reversals, even across the cyclic junction. In each walk using
$e_i$ the two traversals are separated on both sides by nonempty cycle
walks. The inverse word in the second walk is $y_i^{-2}$ or
$x_i^{-1}y_i^{-2}$. Repeated turns around $y_i$ have the same orientation,
and distinct cycles share no edges.

For a walk with cyclic vertex sequence $w_0,\ldots,w_{\ell-1}$, use
a private inner cycle $a_0,\ldots,a_{\ell-1}$ and a private center $c$.
Include the triangles
\[
    [w_j,w_{j+1},a_j],\qquad [w_{j+1},a_j,a_{j+1}],\qquad
    [c,a_j,a_{j+1}]
\]
and their faces, with indices modulo $\ell$. On an abstract polygon
with distinct boundary vertices, the first two families triangulate an
annulus and the third caps its inner boundary. Now identify the outer
boundary with its image in $G$ along the prescribed walk. Each $a_j$
is adjacent to just two old vertices, the distinct endpoints $w_j$ and
$w_{j+1}$. Hence the edges from $a_j$ to the boundary remain distinct.
The triangles in the first family have distinct inner vertices.
Those in each of the other two families have distinct inner edges,
and the center distinguishes the two families. Thus only prescribed
boundary identifications occur. The natural map from $W$ to the realization of the
resulting simplicial complex $X$ is a continuous bijection from a
compact space to a Hausdorff space, hence a homeomorphism.

The graph $G$ is triangle-free, as is every inner cycle. A triangle
through $c$ uses an edge of its inner cycle. A triangle with a single
inner vertex and two old vertices uses the corresponding boundary
edge. Two consecutive inner vertices $a_j,a_{j+1}$ have just one
common old neighbor $w_{j+1}$, since $w_j\ne w_{j+2}$ by the absence
of immediate reversals. Private vertices of different disks are never
adjacent. These cases give precisely the displayed triangles.
A four-clique through $c$ would need three pairwise adjacent inner
vertices. One avoiding the centers would contain an inner edge
$a_j a_{j+1}$ since $G$ is triangle-free. Outside the centers its
endpoints have only one common neighbor, $w_{j+1}$. Thus $X$ is flag.
Every edge of $G$ occurs on a disk boundary, and every new edge lies in
a displayed triangle. This proves purity, and $X$ is connected since
$G$ is.

Place $v_i$ and its two cycles in layer $i$. Put all private vertices
of each disk in the earliest layer met by its walk. Each walk meets
at most two consecutive layers, so the required edge condition holds.
Layer zero contains at most $7+9+11+19=46$ vertices, accounting for
the cycles, the initial disk and the two disks at position zero.
Intermediate layers omit the initial disk, and layer $k$ contains just
$7+5=12$ vertices.
\end{proof}

\begin{proof}[Proof of Theorem~\ref{thm:main}]
Apply Theorem~\ref{thm:compression} to the complex of
Lemma~\ref{lem:binary}. Since $N=\ln m/\ln 2+O(1)$ and
$\ln N=\ln\ln m+O(1)$, the resulting pure two-dimensional flag model
of $M_m$ gives
\[
    u(m)\le \sqrt{\ln m}\,\exp\!\bigl(O(\sqrt{\ln\ln m})\bigr)
    \qquad (m\to\infty).
\]
The cellular boundary of the disk in $M_m$ is multiplication by $m$,
so $H_1(M_m;\mathbb Z)\cong C_m$ and $t(m)\le u(m)$.
By Proposition~\ref{prop:image} and its consequence in
Section~\ref{sec:lower}, $t(m)/\sqrt{\ln m}\to\infty$.
Taking logarithms and dividing by $\ln\ln m$ shows that both minima
are $(\ln m)^{1/2+o(1)}$.
\end{proof}

\newpage
\subsection*{Finite abelian groups}

For a nontrivial finite abelian group $A$, let $v(A)$ be the minimum
number of vertices of a flag complex $X$ with $H_1(X;\mathbb Z)\cong A$.

\begin{corollary}\label{cor:abelian}
Let $A=\bigoplus_{i=1}^s C_{m_i}$, where each $m_i\ge2$, and put
$L=\ln |A|$. There is a pure two-dimensional flag complex $Z$ with
\[
   Z\simeq\bigvee_{i=1}^s M_{m_i},
   \qquad f_0(Z)\le\sqrt L\,\exp\!\bigl(O(\sqrt{\ln L})\bigr)
   \quad (|A|\to\infty).
\]
In particular, $v(A)=L^{1/2+o(1)}$ uniformly as $|A|\to\infty$.
For groups of odd order, $v(A)/\sqrt L\to\infty$.
\end{corollary}

\begin{proof}
For each $m_i$ take the model of Lemma~\ref{lem:binary}. For $i<s$,
identify the last vertex of the $i$th base path with the first vertex
of the next path and merge the two layers. Consecutive models meet at a single
vertex and there are no other identifications. Every clique lies in one
model, so the union is flag and pure of dimension two. Collapsing the
concatenated path gives the wedge of the individual path quotients.
Collapsing any of these paths is a homotopy equivalence
\cite[Proposition~0.17]{Hatcher}, so the union is homotopy equivalent
to $\bigvee_i M_{m_i}$.

Each merged layer has at most $12+46-1=57$ vertices. Edges still lie
within one layer or join successive layers, and the number of layers is
\[
   1+\sum_{i=1}^s\left\lfloor\frac{\ln m_i}{\ln 2}\right\rfloor
   \le 1+\frac{L}{\ln 2}.
\]
Theorem~\ref{thm:compression} now gives $Z$, with
$H_1(Z;\mathbb Z)\cong\bigoplus_i C_{m_i}=A$.

Conversely, let $X$ realize $v(A)=n$ and let $r$ be the rational rank
of its triangle boundary matrix. As in Section~\ref{sec:lower}, the
torsion subgroup of its cokernel is $A$. By Smith normal form, $|A|$
divides every nonzero minor of order $r$. Each column has Euclidean
norm $\sqrt3$, so Hadamard's inequality gives
$|A|\le 3^{r/2}$ with $r\le\binom n2$. Thus $n\gg\sqrt L$, which
proves the exponent claim. If $|A|$ is odd, then $2A=A$, and
Proposition~\ref{prop:image} gives $L=o(n^2)$.
\end{proof}

\subsection*{Further questions}
Can the logarithmic factor in Proposition~\ref{prop:image} be removed?
In particular, is $\ln m=O(a(n))$ for $n=t(m)$? How large can the ratio
$u(m)/t(m)$ be as $m$ varies?